\documentclass[11pt]{article}
\usepackage[letterpaper,textwidth=6.45in,textheight=9.3in,centering]{geometry}
\usepackage[T1]{fontenc}
\usepackage{lmodern}
\usepackage{amsmath,amssymb,amsthm}
\usepackage{enumitem,microtype,needspace}
\usepackage[hidelinks,hyperfootnotes=false,
  pdfauthor={Zhe Dong, Jicheng Tao and Yafei Zhao},
  pdftitle={Fourier multipliers and amenability of discrete groups}]{hyperref}

\newtheorem{theorem}{Theorem}[section]
\newtheorem{proposition}[theorem]{Proposition}
\newtheorem{lemma}[theorem]{Lemma}

\newtheorem*{weightpreview}{Theorem~\ref{thm:weights}}
\newtheorem*{mainpreview}{Theorem~\ref{thm:main}}
\numberwithin{equation}{section}

\newcommand{\cb}{\mathrm{cb}}
\newcommand{\MC}{M_{\cb}A}
\newcommand{\VN}{\mathrm{VN}}
\newcommand{\HS}{\mathrm{HS}}
\newcommand{\cK}{\mathcal K}
\newcommand{\id}{\mathrm{id}}
\newcommand{\1}{\mathbf 1}
\newcommand{\ip}[2]{\langle #1,#2\rangle}
\DeclareMathOperator{\supp}{supp}
\DeclareMathOperator{\Stab}{Stab}
\title{\vspace{-1.6em}Fourier multipliers and amenability of discrete groups}
\author{Zhe Dong, Jicheng Tao and Yafei Zhao}
\date{}

\newcommand{\cE}{\mathcal E}
\newcommand{\cS}{\mathcal S}
\newcommand{\cB}{\mathcal B}
\newcommand{\R}{\mathbb R}
\newcommand{\Tr}{\operatorname{Tr}}
\newcommand{\F}{F{\o}lner}
\begin{document}
\maketitle
\vspace{-1.6em}
\begin{abstract}
We prove that a countable discrete group is amenable if and only if
every bounded multiplier of its Fourier algebra is completely bounded.
If the group is nonamenable, the ratio of the completely bounded
norm to the multiplier norm is unbounded even on nonzero finitely
supported multipliers.
\end{abstract}
\begin{quotation}\small

\end{quotation}

\setlength{\abovedisplayskip}{8pt plus 2pt minus 3pt}
\setlength{\belowdisplayskip}{8pt plus 2pt minus 3pt}

\section{Introduction}\label{sec:intro}

Let $\Gamma$ be a countable discrete group. The left translations
$\lambda(s)$ on $\ell^2(\Gamma)$ generate the group von Neumann
algebra $\VN(\Gamma)$. A Fourier multiplier $T_\varphi$ acts on these
generators by $T_\varphi(\lambda(s))=\varphi(s)\lambda(s)$. For which
groups does boundedness of $T_\varphi$ on $\VN(\Gamma)$ imply a
uniform bound on the norms of the maps
$[x_{ij}]\mapsto[T_\varphi(x_{ij})]$ for all matrix sizes?

\subsection{Background}

The left regular representation of $\Gamma$ on $\ell^2(\Gamma)$ is
given by $(\lambda(s)\xi)(x)=\xi(s^{-1}x)$.
Eymard~\cite{Eymard} introduced the Fourier algebra $A(\Gamma)$
and the Fourier--Stieltjes algebra $B(\Gamma)$ in 1964. Their elements
$u\in A(\Gamma)$ and $v\in B(\Gamma)$ admit the representations
\begin{align*}
 u(s)&=\ip{\lambda(s)\xi}{\zeta}, & \xi,\zeta&\in\ell^2(\Gamma),
       & \|u\|_A&=\inf\|\xi\|_2\|\zeta\|_2,\\
 v(s)&=\ip{\sigma(s)a}{b}, & a,b&\in\mathcal H_\sigma,
       & \|v\|_B&=\inf\|a\|\|b\|.
\end{align*}
Here $\sigma$ ranges over unitary representations of $\Gamma$, and each
infimum runs over all realizations of the indicated function.

For $\varphi\in\ell^\infty(\Gamma)$ let $m_\varphi u=\varphi u$.
The multiplier algebra $MA(\Gamma)$ consists of those $\varphi$
for which $m_\varphi$ is bounded on $A(\Gamma)$. Under the identification
$A(\Gamma)^*=\VN(\Gamma)=\{\lambda(s):s\in\Gamma\}''$, the adjoint
$T_\varphi=m_\varphi^*$ satisfies $T_\varphi(\lambda(s))=\varphi(s)\lambda(s)$. Define
\[
 \|\varphi\|_M=\|T_\varphi\|,\qquad
 \|\varphi\|_{\cb}=\sup_{d\ge1}\|\id_{M_d}\otimes T_\varphi\|,\qquad
 \MC(\Gamma)=\{\varphi\in MA(\Gamma):\|\varphi\|_{\cb}<\infty\}.
\]
Applying Theorem~2.2 in~\cite{dCH} to unitary representations gives
the first of the contractive inclusions
\begin{equation}\label{eq:chain}
 B(\Gamma)\subseteq\MC(\Gamma)\subseteq MA(\Gamma).
\end{equation}

Renaud proved the equality $B(\Gamma)=MA(\Gamma)$ for amenable groups
(Theorem~1 in~\cite{Renaud}). Nebbia proved the converse for discrete
groups (Theorem~2 in~\cite{Nebbia}), and Losert extended it to
locally compact groups (Theorem~1 in~\cite{Losert}). For discrete
groups, Bo\.zejko's characterization in~\cite{Boz85}, together with
the Bo\.zejko--Fendler theorem in~\cite{BF}, gives the second of the
following equivalences.
\[
 \begin{aligned}
 B(\Gamma)=MA(\Gamma)  &\quad\Longleftrightarrow\quad
         \Gamma\text{ is amenable},\\
 B(\Gamma)=\MC(\Gamma) &\quad\Longleftrightarrow\quad
         \Gamma\text{ is amenable}.
 \end{aligned}
\]
The remaining question concerns the second inclusion in
\eqref{eq:chain}. Can $\MC(\Gamma)=MA(\Gamma)$ hold for a
nonamenable discrete group?

For the nonamenable free group $\mathbb F_2$ on two generators,
Bo\.zejko used lacunary sets to prove
$\MC(\mathbb F_2)\subsetneq MA(\mathbb F_2)$
(Theorem~2 in~\cite{Boz82}). Haagerup, Steenstrup and Szwarc gave
an explicit radial function in $MA(\mathbb F_2)\setminus\MC(\mathbb F_2)$
(Proposition~4.8 in~\cite{HSS}). Battseren proved strict inclusion
for uniform lattices in $\mathrm{SL}(3,\R)$ using tame cuts
(Theorem~A in~\cite{Battseren}). He conjectured that equality
characterizes amenability among countable discrete groups
(Conjecture~1.2 in~\cite{Battseren}). Losert states in~\cite{LosertSL}
that $\MC(G)$ and $MA(G)$ coincide isometrically for the nonamenable
group $G=\mathrm{PSL}(2,\R)$ with its usual Lie group topology.
This topology is nondiscrete, so the example falls outside the scope
of the conjecture.

\subsection{Main results}

We prove Battseren's conjecture. In fact, a uniform comparison of
the two norms on the space $c_{00}(\Gamma)$ of finitely supported
functions already forces amenability.

\newcommand{\MainResult}{%
For a countable discrete group $\Gamma$, the following are equivalent.
\begin{enumerate}[label=\textup{(\roman*)},leftmargin=2.7em,
                  itemsep=2pt,topsep=4pt,parsep=0pt]
\item $\Gamma$ is amenable.
\item $MA(\Gamma)=\MC(\Gamma)$ as sets.
\item There exists a constant $1\le K<\infty$ such that
\[
       \|\varphi\|_{\cb}\le K\|\varphi\|_M
                       \qquad(\varphi\in c_{00}(\Gamma)).
\]
\end{enumerate}
In the amenable case the norms agree on $MA(\Gamma)$.}

\begin{samepage}
\begin{mainpreview}[Main Theorem]
\MainResult
\end{mainpreview}
\end{samepage}

A \emph{weight} is a nonnegative function $w\in c_{00}(\Gamma)$.
We call $w$ \emph{symmetric} if $w(g)=w(g^{-1})$ for all $g\in\Gamma$.
For each weight $w$ define
\begin{align}
 D_\Gamma(w)&=\sup_{\substack{F\subseteq\Gamma\\0<|F|<\infty}}
       \frac{1}{|F|}\sum_{g\in\Gamma}w(g)|gF\cap F|,\label{eq:D}\\
 Q_\Gamma(w)&=\sup_{\|\xi\|_2=\|\zeta\|_2=1}
       \sum_{g\in\Gamma}w(g)|\ip{\lambda(g)\xi}{\zeta}|^2.\label{eq:Q}
\end{align}
The \emph{indicator test} $D_\Gamma$ uses the vectors
$\xi_F=|F|^{-1/2}\1_F$, whereas $Q_\Gamma$ uses squared absolute
values of coefficients of arbitrary unit vectors. Note that
\[
 \ip{\lambda(g)\xi_F}{\xi_F}=\frac{|gF\cap F|}{|F|},\qquad
 \sum_g w(g)|gF\cap F|=\sum_{x,y\in F}w(xy^{-1}).
\]
Replacing $F$ by $F^{-1}$ in the last sum identifies $D_\Gamma(w)$
with the norm $N'(w)$ of Gerasimova, Gruber, Monod and Thom
(equation~(5) in~\cite{GGMT}). We omit subscripts when the group
is clear.

For a fixed weight $w$, consider the signed square roots
$\varphi_\varepsilon(g)=\varepsilon_g\sqrt{w(g)}$ with
$\varepsilon_g\in\{-1,1\}$. Proposition~\ref{prop:finite} gives
\[
 \frac{\sqrt{D(w)}}{2\sqrt3}\le\max_\varepsilon\|\varphi_\varepsilon\|_{\cb},
 \qquad \max_\varepsilon\|\varphi_\varepsilon\|_M\le\sqrt{Q(w)}.
\]
Thus \textup{(iii)} implies $D(w)\le12K^2 Q(w)$. The main step is
to show that such a comparison forces amenability.

\newcommand{\ComparisonFormula}{%
  D_\Gamma(w)\le C Q_\Gamma(w)
        \qquad(0\le w\in c_{00}(\Gamma)).}
\newcommand{\WeightCriterion}[1]{%
A countable discrete group $\Gamma$ is amenable if and only if there
exists a constant $1\le C<\infty$ such that
#1%
It suffices to require this inequality for symmetric weights.
If $\Gamma$ is amenable, then $D_\Gamma(w)=Q_\Gamma(w)=\|w\|_1$
for every weight $w$.}

\Needspace{8\baselineskip}
\begin{weightpreview}
\WeightCriterion{%
\begin{equation}\label{eq:comparison}
  \ComparisonFormula
\end{equation}}
\end{weightpreview}

Section~\ref{sec:prelim} collects the operator estimates.
In Section~\ref{sec:localization} we test \eqref{eq:comparison} on
normalized convolution powers $w_N$ in a finitely generated
nonamenable subgroup. If $D(w_N)/Q(w_N)$ stays bounded, the lower
bound for $D(w_N)$ gives $NQ(w_N)\to\infty$. We use this growth
to localize near maximizers of $Q(w_N)$ at a positive eigenfunction
along a subsequence.
In Section~\ref{sec:criterion} we prove that its stabilizer is amenable.
By translating averages over this subgroup, we obtain symmetric weights
with arbitrarily large $D(w)/Q(w)$ and complete the proof of the weight
criterion.
Section~\ref{sec:finite} relates the two tests to the multiplier norms
and proves the main theorem.

\section{Preliminaries and auxiliary lemmas}\label{sec:prelim}

Inner products are linear in the first variable. Write $e$ for the
identity of $\Gamma$ and $\delta_s$ for the point mass at $s$.
On $\mathbb C[\Gamma]=c_{00}(\Gamma)$ we use the convolution and involution
\[
 (a*b)(x)=\sum_{g\in\Gamma}a(g)b(g^{-1}x),\qquad
 a^*(x)=\overline{a(x^{-1})}.
\]
Write $a^{*n}$ for the $n$-fold convolution of $a$ with itself.
We use the same symbol $\lambda$ for the left regular representation
and its linear extension to $\mathbb C[\Gamma]$, so
\[
 \lambda(a)=\sum_g a(g)\lambda(g),\qquad
 \lambda(a*b)=\lambda(a)\lambda(b),\qquad
 \lambda(a^*)=\lambda(a)^*.
\]
When several groups occur, we write $\lambda_\Gamma$ for the left
regular representation of $\Gamma$. We denote the bounded operators
on a Banach space $E$ by $\cB(E)$.

\subsection{Fourier multipliers}

By Theorem~3.10 in~\cite{Eymard}, $A(\Gamma)$ is the predual of
$\VN(\Gamma)$. The function $u(s)=\ip{\lambda(s)\xi}{\zeta}$
corresponds to the normal functional $T\mapsto\ip{T\xi}{\zeta}$.
We also use the isometry $B(\Gamma)=C^*(\Gamma)^*$, under which the
value at $s$ is obtained by pairing with the canonical unitary of
$C^*(\Gamma)$ (see~(2.3) in~\cite{Eymard}).

\begin{lemma}\label{lem:Fourier}
Every $\varphi\in c_{00}(\Gamma)$ lies in $\MC(\Gamma)$, and
\begin{equation}\label{eq:finite}
 T_\varphi(T)=\sum_g\varphi(g)\ip{T\delta_e}{\delta_g}\lambda(g)
 \qquad(T\in\VN(\Gamma)).
\end{equation}
For $\varphi\in\MC(\Gamma)$ and a nonempty finite $F\subseteq\Gamma$,
the Schur multiplier on $\cB(\ell^2(F))$ satisfies
\begin{equation}\label{eq:schur}
 \big\|[\varphi(xy^{-1})a_{xy}]_{x,y\in F}\big\|
 \le\|\varphi\|_{\cb}\,\|[a_{xy}]_{x,y\in F}\|.
\end{equation}
\end{lemma}
\begin{proof}
Each summand on the right of \eqref{eq:finite} is a normal functional
times a fixed operator. The sum therefore defines a normal completely
bounded map. It sends $\lambda(s)$ to $\varphi(s)\lambda(s)$, so its
preadjoint is multiplication by $\varphi$. For \eqref{eq:schur}, conjugate $[a_{xy}]\otimes I$
by the unitary $U=\operatorname{diag}(\lambda(x))_{x\in F}$. Then
\begin{align*}
 U([a_{xy}]\otimes I)U^*&=[a_{xy}\lambda(xy^{-1})],\\
 U^*(\id\otimes T_\varphi)\big(U([a_{xy}]\otimes I)U^*\big)U
   &=[\varphi(xy^{-1})a_{xy}]\otimes I .
\end{align*}
Taking norms gives the assertion.
\end{proof}

\subsection{Two formulas for the weight tests}

For $v,u\in\ell^2(\Gamma)$ and a weight $w$, write
$q_w(v,u)=\sum_g w(g)|\ip{\lambda(g)v}{u}|^2$. We shall use the formulas
\begin{equation}\label{eq:tests}
 D(w)=\sup_F\ip{\lambda(w)\xi_F}{\xi_F},\qquad
 \sqrt{Q(w)}=\sup_{\|b\|_2\le1}\|\lambda(\sqrt w\,b)\|.
\end{equation}
Here $\xi_F=|F|^{-1/2}\1_F$ and $F$ ranges over nonempty finite subsets of $\Gamma$.
The first identity follows from \eqref{eq:D}. For the second, take
the supremum over unit vectors
$v,u$ in
\[
 \sup_{\|b\|_2\le1}\big|\ip{\lambda(\sqrt w\,b)v}{u}\big|
 =\left(\sum_g w(g)|\ip{\lambda(g)v}{u}|^2\right)^{1/2}.
\]

\begin{lemma}\label{lem:restriction}
If $G\le\Gamma$ and a weight $w$ on $G$ is extended by zero, then
\[
 D_G(w)=D_\Gamma(w),\qquad Q_G(w)=Q_\Gamma(w).
\]
\end{lemma}
\begin{proof}
Choose a representative $a$ of each right coset $Ga$.
For a finite $F\subseteq\Gamma$ set $F_a=(F\cap Ga)a^{-1}$.
Left translation by $g\in G$ preserves each $Ga$, so
\[
 \sum_{g\in G}w(g)|gF\cap F|
 =\sum_a\sum_{g\in G}w(g)|gF_a\cap F_a|
 \le D_G(w)\sum_a|F_a|=D_G(w)|F|.
\]
Testing on $F\subseteq G$ gives the reverse inequality. For $Q$, note that
$\lambda_\Gamma\big|_G$ is a direct sum of copies of $\lambda_G$,
one on each $\ell^2(Ga)$. In \eqref{eq:tests} only $b|_G$ contributes,
and every $b$ in the unit ball of $\ell^2(G)$ extends by zero to
the unit ball of $\ell^2(\Gamma)$.
\end{proof}

\subsection{Conjugation on Hilbert--Schmidt operators}

Write $\cS_2=\HS(\ell^2(\Gamma))$ for the Hilbert space of
Hilbert--Schmidt operators, with
\[
 \ip{T}{S}_2=\Tr(S^*T),\qquad \|T\|_2^2=\Tr(T^*T).
\]
We reserve $\|T\|$ for the operator norm. Viewing $v\in\ell^2(\Gamma)$
as the column operator $\alpha\mapsto\alpha v$ from $\mathbb C$ to
$\ell^2(\Gamma)$, we have
\[
 (vv^*)u=\ip{u}{v}v,\qquad \|vv^*\|_2=\|v\|_2^2 .
\]
For a unit vector $v$ we write $p_v=vv^*$ for the rank-one
orthogonal projection onto $\mathbb C v$.

The conjugation representation on $\cS_2$ is given by
\[
 \pi(g)T=\lambda(g)T\lambda(g)^*,\qquad \pi(a)=\sum_g a(g)\pi(g).
\]
Write $T(x,y)=\ip{T\delta_y}{\delta_x}$. In the coordinates $(x,xz)$
we have $(\pi(g)T)(x,xz)=T(g^{-1}x,g^{-1}xz)$. Thus $\pi$ is a
direct sum of copies of $\lambda$, one for each $z\in\Gamma$.
Moreover, $\pi(g)(vv^*)=(\lambda(g)v)(\lambda(g)v)^*$, so
$\ip{\pi(g)(vv^*)}{uu^*}_2=|\ip{\lambda(g)v}{u}|^2$.
It follows that
\begin{equation}\label{eq:HS}
 \|\pi(a)\|=\|\lambda(a)\|,\qquad
 q_w(v,u)=\ip{\pi(w)(vv^*)}{uu^*}_2 .
\end{equation}
When $\lambda(w)\ge0$, the operator $\pi(w)$ is positive on $\cS_2$.
Writing \eqref{eq:HS} as
\[
 q_w(v,u)=\ip{\pi(w)^{1/2}(vv^*)}{\pi(w)^{1/2}(uu^*)}_2
\]
shows that $q_w(v,u)=q_w(u,v)$, since $q_w$ is real-valued.
Cauchy--Schwarz now gives
\begin{equation}\label{eq:qcs}
 q_w(v,u)^2\le q_w(v,v)q_w(u,u),\qquad
 Q(w)=\sup_{\|v\|_2=1}q_w(v,v).
\end{equation}

The next lemma bounds the quadratic form of $\pi(w)$ in terms of
$D(w)$. We will apply it to finite sums of rank-one projections
with nonnegative coefficients in the proof of Proposition~\ref{prop:H}.

\begin{lemma}\label{lem:trace}
For every weight $w$ and every positive trace-class operator $T$
on $\ell^2(\Gamma)$,
\begin{equation}\label{eq:trace}
 \ip{\pi(w)T}{T}_2\le 2D(w)\,\|T\|\Tr(T).
\end{equation}
\end{lemma}
\begin{proof}
Put $V=T^{1/2}\in\cS_2$ and $b(x)=T(x,x)=\|V\delta_x\|_2^2$.
Then $b\ge0$ and $\sum_xb(x)=\|V\|_2^2=\Tr(T)<\infty$.
For fixed $g\in\Gamma$, cyclicity of the trace gives
\[
 \ip{\pi(g)T}{T}_2
 =\Tr\big(T\lambda(g)T\lambda(g)^*\big)=\|V\lambda(g)V\|_2^2 .
\]
Let $E$ be the orthogonal projection onto $\ell^2(\{x:b(x)\le b(gx)\})$.
Split the product as
\[
 V\lambda(g)V=V\lambda(g)EV+\big((I-E)\lambda(g)^*V\big)^*V .
\]
We have $\|V\|^2=\|T\|$. Computing the Hilbert--Schmidt norms
of $EV$ and $(I-E)\lambda(g)^*V$ on the standard basis via their
adjoints $VE$ and $V\lambda(g)(I-E)$, we obtain
\begin{align*}
 \|V\lambda(g)V\|_2^2
 &\le 2\|T\|\big(\|EV\|_2^2+\|(I-E)\lambda(g)^*V\|_2^2\big)\\
 &=2\|T\|\left(\sum_{b(x)\le b(gx)} b(x)
             +\sum_{b(x)>b(gx)} b(gx)\right)\\
 &=2\|T\|\sum_x\min\{b(x),b(gx)\}.
\end{align*}
For any nonnegative $b\in\ell^1(\Gamma)$ the sets $F_t=\{x:b(x)>t\}$
are finite for $t>0$, since $t|F_t|\le\|b\|_1$. Integrating the
indicators of the level sets and using Tonelli's theorem gives
\begin{equation}\label{eq:levels}
 \begin{aligned}
 \sum_{g,x} w(g)\min\{b(x),b(gx)\}
 &=\int_0^\infty\sum_g w(g)|gF_t\cap F_t|\,dt\\
 &\le D(w)\int_0^\infty |F_t|\,dt=D(w)\sum_x b(x).
 \end{aligned}
\end{equation}
Multiplying the bound for $\|V\lambda(g)V\|_2^2$ by $w(g)$
and summing over $g$ now gives \eqref{eq:trace}.
\end{proof}

\section{Convolution powers and localization of near maximizers}\label{sec:localization}

We first test \eqref{eq:comparison} on normalized convolution powers
$w_N$. If the ratios $D(w_N)/Q(w_N)$ stay bounded, what does this
tell us about near maximizers of $Q(w_N)$? Proposition~\ref{prop:local}
shows that, along a subsequence, we can choose near maximizers whose
supports map into arbitrarily small neighborhoods of a single positive
eigenfunction under the orbit map.

By Lemma~\ref{lem:restriction} we may pass to a subgroup. We choose
a finitely generated one using the \F{} criterion. A countable
discrete group is amenable if and only if it admits a left \F{}
sequence, that is, a sequence $\{F_m\}_{m\ge1}$ of nonempty finite
sets with $|sF_m\triangle F_m|/|F_m|\to0$ for every group element $s$.

\begin{lemma}\label{lem:gap}
Every countable nonamenable group $\Lambda$ has a finitely generated
nonamenable subgroup $G$ and a symmetric finitely supported probability
$\mu$ on $G$ such that
\[
 G=\langle\supp\mu\rangle,\qquad \mu(e)\ge\tfrac12,\qquad
 0\le P=\lambda_G(\mu),\qquad
 0<\rho=\|P\|=\|\lambda_\Lambda(\mu)\|<1 .
\]
\end{lemma}
\begin{proof}
Choose $\epsilon>0$ and a finite symmetric set $S\subseteq\Lambda$
containing $e$ such that $\max_{s\in S}|sF\triangle F|\ge\epsilon |F|$
for every nonempty finite $F\subseteq\Lambda$. This also holds for
$F\subseteq G=\langle S\rangle$, so $G$ is nonamenable. Set
$\mu=\frac12(\delta_e+|S|^{-1}\1_S)$, so $\supp\mu=S$. Since
$|S|^{-1}\sum_{s\in S}\lambda(s)$ is a self-adjoint contraction,
$0\le P\le I$. Moreover,
$\rho\ge\ip{P\delta_e}{\delta_e}=\mu(e)$.
The right coset decomposition gives the norm equality.

We include the short argument for $\rho<1$, the direction of
Kesten's criterion we need
(see Section~2 in~\cite{Kesten} and the main theorem in~\cite{KestenMean}).
Suppose $\rho=1$. Since $P$ has nonnegative entries, we can choose
a sequence $\{v_n\}_{n\ge1}$ of finitely supported nonnegative unit
vectors with $\ip{Pv_n}{v_n}\to1$. Hence
\[
 \sum_s\mu(s)\|\lambda(s)v_n-v_n\|_2^2=2(1-\ip{Pv_n}{v_n})\to0.
\]
The level sets $F_{n,t}=\{v_n^2>t\}$ contradict the choice of $S$, since
\begin{align*}
 \epsilon
 &=\epsilon\int_0^\infty |F_{n,t}|\,dt
 \le\sum_{s\in S}\int_0^\infty |sF_{n,t}\triangle F_{n,t}|\,dt\\
 &=\sum_{s\in S}\|\lambda(s)(v_n^2)-v_n^2\|_1
 \le 2\sum_{s\in S}\|\lambda(s)v_n-v_n\|_2\longrightarrow0.
 \qedhere
\end{align*}
\end{proof}

Fix $G$, $\mu$, $P$ and $\rho$ as in Lemma~\ref{lem:gap}.
Consider the sequence $\{w_N\}_{N\ge1}$ of symmetric weights defined by
\begin{equation}\label{eq:powers}
 w_N=\rho^{-N}\mu^{*N},\qquad
 \lambda(w_N)=(P/\rho)^N .
\end{equation}
Testing \eqref{eq:Q} on $\xi=\zeta=\delta_e$ gives
$Q(w_N)\ge w_N(e)\ge(\mu(e)/\rho)^N>0$.
Although $\|\lambda(w_N)\|=1$, the supremum in $D(w_N)$ runs only
over normalized indicators. We now give a lower bound for this supremum.

\begin{lemma}\label{lem:root}
For every $N\ge1$, $\displaystyle D(w_N)\ge\frac{\sqrt\rho}{4\pi\sqrt N}$.
\end{lemma}
\begin{proof}
Fix $N$. Since $P\ge0$ and $\|P\|=\rho$, density and
$|\ip{Pu}{u}|\le\ip{P|u|}{|u|}$ give a finitely supported unit
vector $v\ge0$ with $\rho-\ip{Pv}{v}\le\rho/(4N)$.
To recover the level sets of $v^2$ by averaging, set
\[
 v_t(x)=v(x)^{1+\mathrm i t}\quad(x\in\supp v),\qquad
 v_t(x)=0\quad(x\notin\supp v).
\]
Thus $\|v_t\|_2=1$ for every $t\in\R$.

\emph{Averaging over the phases.}
For $a,b>0$, Fourier inversion of $u\mapsto e^{-|u|}$ gives
\[
 \int_\R a^{1+\mathrm i t}b^{1-\mathrm i t}\frac{dt}{\pi(1+t^2)}
 =ab\,e^{-|\log(a/b)|}=\min\{a^2,b^2\}.
\]
The sum defining $\ip{\lambda(w_N)v_t}{v_t}$ is finite. Integrating term by
term and applying \eqref{eq:levels} to $v^2$ gives
\begin{equation}\label{eq:phase}
 \int_\R\ip{\lambda(w_N)v_t}{v_t}\frac{dt}{\pi(1+t^2)}
 =\sum_{g,x}w_N(g)\min\{v(x)^2,v(gx)^2\}\le D(w_N) .
\end{equation}

\emph{A lower bound near $t=0$.}
For $a,b>0$ put $r=\log(a/b)$. The inequality $r^2\le2\cosh r$ gives
\[
 ab(1-\cos(tr))\le\tfrac12 t^2ab r^2\le\tfrac12t^2(a^2+b^2).
\]
Both quadratic forms below are real because $P$ is self-adjoint.
Taking real parts and applying this estimate, we obtain
\begin{align*}
 \ip{Pv}{v}-\ip{Pv_t}{v_t}
 &=\sum_{\substack{s,x\\v(x)v(sx)>0}}\mu(s)v(x)v(sx)
     \left[1-\cos\left(t\log\frac{v(x)}{v(sx)}\right)\right]\\
 &\le\frac{t^2}{2}\sum_{s,x}\mu(s)\big(v(x)^2+v(sx)^2\big)=t^2 .
\end{align*}
Applying $1-u^N\le N(1-u)$ on $[0,1]$ to $P/\rho$ yields
$I-\lambda(w_N)=I-(P/\rho)^N\le (N/\rho)(\rho I-P)$.
Set $\alpha_N=\frac12\sqrt{\rho/N}$. For $|t|\le\alpha_N$,
\begin{align*}
 1-\ip{\lambda(w_N)v_t}{v_t}
 &\le\frac{N}{\rho}\big(\rho-\ip{Pv_t}{v_t}\big)\\
 &\le\frac{N}{\rho}\left(\frac{\rho}{4N}+t^2\right)
 \le\frac14+\frac{N\alpha_N^2}{\rho}=\frac12 .
\end{align*}
Hence $\ip{\lambda(w_N)v_t}{v_t}\ge1/2$ on $[-\alpha_N,\alpha_N]$.
On this interval $1+t^2\le1+\alpha_N^2\le 5/4<2$, so
$1/(\pi(1+t^2))\ge1/(2\pi)$. Positivity of $\lambda(w_N)$ allows us to
restrict the integral in \eqref{eq:phase} to this interval. Thus
\begin{align*}
 D(w_N)&\ge\int_{-\alpha_N}^{\alpha_N}
           \ip{\lambda(w_N)v_t}{v_t}\,\frac{dt}{\pi(1+t^2)}\\
    &\ge\int_{-\alpha_N}^{\alpha_N}\frac12\cdot\frac1{2\pi}\,dt
     =\frac{2\alpha_N}{4\pi}
     =\frac1{4\pi}\sqrt{\frac{\rho}{N}}
     =\frac{\sqrt\rho}{4\pi\sqrt N}.
 \qedhere
\end{align*}
\end{proof}

If the ratios $D(w_N)/Q(w_N)$ are unbounded, the weights $w_N$
already rule out \eqref{eq:comparison}. For the rest of this section
suppose that $D(w_N)\le C Q(w_N)$ for all $N$. Lemma~\ref{lem:root}
then gives
\begin{equation}\label{eq:growth}
 NQ(w_N)\ge\frac{N D(w_N)}{C}\ge\frac{\sqrt{\rho N}}{4\pi C}
 \longrightarrow\infty .
\end{equation}

To control the effect of translation on near maximizers, we first
study positive eigenfunctions of $P$. Their values at $x$ and $sx$
determine the factors in the translation estimate below. Write $S=\supp\mu$. By symmetry,
$(Ph)(x)=\sum_{s\in S}\mu(s)h(sx)$ for any function $h$ on $G$.
We equip the space
\[
 \cK=\{h:G\to(0,\infty):h(e)=1,\ Ph=\rho h\}
\]
with the topology of pointwise convergence.

\begin{lemma}\label{lem:space}
The space $\cK$ is nonempty, compact and metrizable. For every
$h\in\cK$, $s\in S$ and $x\in G$,
\begin{equation}\label{eq:harnack}
 \frac{\mu(s)}{\rho}\le \frac{h(sx)}{h(x)}
                         \le \frac{\rho}{\mu(s)} .
\end{equation}
\end{lemma}
\begin{proof}
Choose nonnegative unit vectors $\{v_n\}_{n\ge1}$ with $\ip{Pv_n}{v_n}\to\rho$.
Since $0\le P\le\rho I$,
\[
 \|(\rho I-P)v_n\|_2^2
 \le\rho\big(\rho-\ip{Pv_n}{v_n}\big)\to0 .
\]
Set $h_n(x)=\ip{\lambda(x)v_n}{v_n}$. Since $0\le h_n\le1$ and $G$
is countable, $\{h_n\}_{n\ge1}$ has a subsequence converging pointwise to $h_0$
with $h_0(e)=1$. By symmetry of $\mu$ and self-adjointness of $P$,
\begin{align*}
 (Ph_n)(x)
 &=\sum_{s\in S}\mu(s)h_n(sx)
 =\ip{P\lambda(x)v_n}{v_n}=\ip{\lambda(x)v_n}{Pv_n},\\
 |(Ph_n)(x)-\rho h_n(x)|
 &=\big|\ip{\lambda(x)v_n}{(P-\rho I)v_n}\big|
 \le\|(P-\rho I)v_n\|_2\longrightarrow0 .
\end{align*}
As $\mu$ has finite support, passing to the limit gives $Ph_0=\rho h_0$.
A zero of $h_0$ would propagate along $S$ to $e$, so $h_0>0$.

The equations at $x$ and $sx$ give
$\mu(s)h(sx)\le\rho h(x)$ and $\mu(s)h(x)\le\rho h(sx)$.
Iterating \eqref{eq:harnack} along words bounds each coordinate
above and away from zero uniformly on $\cK$. The defining equations
are closed in the resulting countable product of compact intervals.
\end{proof}

Right translations commute with $P$. After normalization they give
a continuous left action of $G$ on $\cK$. Write
\begin{equation}\label{eq:action}
 (a\cdot h)(b)=\frac{h(ba)}{h(a)},\qquad r_b(h)=h(b),\qquad
 r_{ab}(h)=r_a(b\cdot h)r_b(h).
\end{equation}

We will use the same translation estimate on $G$, on $G\times G$
with the diagonal action and, in Section~\ref{sec:criterion}, on a
coset space. For a countable $G$-set $Y$ define
\[
 (P_Y f)(y)=\sum_s\mu(s)f(sy),\qquad
 \cE_Y(f)=\rho\|f\|_2^2-\ip{P_Yf}{f}
 \quad (f\in\ell^2(Y)).
\]
For a unit vector $f$, the energy $\cE_Y(f)$ measures the difference
between $\rho$ and $\ip{P_Yf}{f}$. A positive eigenfunction $h$ at
$\rho$ makes this difference nonnegative and allows us to estimate
the error in replacing $f(gy)$ by $h(gy)f(y)/h(y)$. We do not require
$h$ to belong to $\ell^2(Y)$.

\begin{lemma}\label{lem:ground}
Suppose $h\colon Y\to(0,\infty)$ and $P_Yh=\rho h$ pointwise. Write
$a_g(y)=h(gy)/h(y)$ and $(U_g f)(y)=f(gy)$. Thus $U_g$ is the
pullback by $y\mapsto gy$ and $U_{gt}=U_tU_g$. For $f\in\ell^2(Y)$,
\begin{equation}\label{eq:ground}
 \cE_Y(f)=\frac12\sum_{s\in S}\mu(s)
       \sum_{y\in Y}\frac{|f(sy)-a_s(y)f(y)|^2}{a_s(y)} .
\end{equation}
For each $g\in G$ there is a constant $C_g$, independent of $Y$
and $h$, such that
\begin{equation}\label{eq:word}
 \|U_g f-a_g f\|_2\le C_g\,\cE_Y(f)^{1/2}.
\end{equation}
\end{lemma}
\begin{proof}
The equations for $h$ at $y$ and $sy$ give, as in \eqref{eq:harnack},
\[
 \frac{\mu(s)}{\rho}\le a_s(y)\le\frac{\rho}{\mu(s)}
 \quad(s\in S),\qquad \sum_s\mu(s)a_s(y)=\rho .
\]
Thus all terms in the expansion of \eqref{eq:ground} are absolutely
summable. Since $a_{s^{-1}}(sy)=1/a_s(y)$ and $\mu(s^{-1})=\mu(s)$,
the substitution $(s,y)\mapsto(s^{-1},sy)$ gives
\[
 \sum_{s,y}\mu(s)\frac{|f(sy)|^2}{a_s(y)}
 =\sum_{s,y}\mu(s)a_s(y)|f(y)|^2=\rho\|f\|_2^2 .
\]
The two square terms therefore contribute $\rho\|f\|_2^2$ after
multiplication by $1/2$. Since $P_Y$ is self-adjoint by symmetry
of $\mu$, the full expansion gives
\begin{align*}
 \frac12\sum_{s,y}\mu(s)\frac{|f(sy)-a_s(y)f(y)|^2}{a_s(y)}
 &=\rho\|f\|_2^2-\operatorname{Re}\sum_{s,y}
       \mu(s)f(sy)\overline{f(y)}\\
 &=\rho\|f\|_2^2-\ip{P_Yf}{f}=\cE_Y(f).
\end{align*}

Fix $s\in S$. Keeping the $s$-term in \eqref{eq:ground} and using
$1/a_s(y)\ge\mu(s)/\rho$ gives
\[
 \cE_Y(f)\ge\frac{\mu(s)}{2}\sum_y\frac{|f(sy)-a_s(y)f(y)|^2}{a_s(y)}
          \ge\frac{\mu(s)^2}{2\rho}\|U_sf-a_sf\|_2^2 .
\]
Taking square roots yields \eqref{eq:word} with
$C_s=\sqrt{2\rho}/\mu(s)$.

For $g=st$ with $s\in S$ we have $U_{st}=U_tU_s$ and
$a_{st}=(U_t a_s)a_t$. Hence
\begin{align*}
 U_{st}f-a_{st}f
 &=U_t(U_sf-a_sf)+(U_ta_s)(U_tf-a_tf),\\
 \|U_{st}f-a_{st}f\|_2
 &\le\frac{\sqrt{2\rho}}{\mu(s)}\,\cE_Y(f)^{1/2}
          +\frac{\rho}{\mu(s)}\|U_tf-a_tf\|_2 .
\end{align*}
Since $U_e f-a_e f=0$, induction on word length proves
\eqref{eq:word} with $C_g$ independent of $Y$ and $h$.
\end{proof}

By Lemma~\ref{lem:space} we may fix $h_0\in\cK$. We seek near
maximizers $z_N$ of $Q(w_N)$ such that the points $x\cdot h_0$
with $x\in\supp z_N$ concentrate at a single point of $\cK$.

For $f\in C(\cK)$ let $D_f$ act by multiplication on $\ell^2(G)$, so that
\[
 (D_fv)(x)=f(x\cdot h_0)v(x),\qquad
 (D_{r_s}v)(x)=\frac{h_0(sx)}{h_0(x)}v(x).
\]
For a unit vector $v\in\ell^2(G)$ put
\begin{equation}\label{eq:S}
 S_{N,v}=\frac{\pi(w_N)p_v}{Q(w_N)}
        =\frac{1}{Q(w_N)}\sum_g w_N(g)p_{\lambda(g)v}.
\end{equation}
By \eqref{eq:HS}, $\ip{S_{N,v}u}{u}=q_{w_N}(v,u)/Q(w_N)\le1$
for every unit vector $u$. Thus $S_{N,v}$ is a positive contraction
on $\ell^2(G)$.
We apply the translation estimate of Lemma~\ref{lem:ground} to its
kernel on $G\times G$.

\begin{lemma}\label{lem:energy}
For each $s\in G$ and every unit vector $v\in\ell^2(G)$,
\begin{equation}\label{eq:conj}
 \|\lambda(s)^*S_{N,v}\lambda(s)-D_{r_s}S_{N,v}\|_2
 \le C_s\sqrt{\frac{\rho}{NQ(w_N)}}.
\end{equation}
In view of \eqref{eq:growth}, it follows that for every $f\in C(\cK)$,
\begin{equation}\label{eq:comm}
 \sup_{\|v\|_2=1}\|[S_{N,v},D_f]\|\longrightarrow0 .
\end{equation}
\end{lemma}
\begin{proof}
On $\ell^2(G\times G)=\cS_2$ the diagonal action gives
$P_{G\times G}=\pi(\mu)$ by symmetry of $\mu$. Since $\pi$ is
a direct sum of copies of $\lambda$,
\[
 0\le\pi(\mu)\le\rho I,\qquad
 \pi(w_N)=\big(\pi(\mu)/\rho\big)^N .
\]
For $0\le t\le1$ we have $N(1-t)t^N\le1$, so
$N(1-t)t^{2N}\le t^N$. Applying this to $\pi(\mu)/\rho$ gives
\[
 (\rho I-\pi(\mu))\pi(w_N)^2\le\frac{\rho}{N}\pi(w_N).
\]
It follows from \eqref{eq:S} that
\begin{align*}
 \cE_{G\times G}(S_{N,v})
 &=\ip{(\rho I-\pi(\mu))S_{N,v}}{S_{N,v}}_2\\
 &=\frac{\ip{(\rho I-\pi(\mu))\pi(w_N)^2p_v}{p_v}_2}{Q(w_N)^2}\\
 &\le\frac{\rho\,q_{w_N}(v,v)}{NQ(w_N)^2}
 \le\frac{\rho}{NQ(w_N)} .
\end{align*}
Set $h(x,y)=h_0(x)$. Then $P_{G\times G}h=\rho h$, and for $T\in\cS_2$ we have
\begin{align*}
 (U_sT)(x,y)&=T(sx,sy)=(\lambda(s)^*T\lambda(s))(x,y),\\
 (a_sT)(x,y)&=\frac{h_0(sx)}{h_0(x)}T(x,y)=(D_{r_s}T)(x,y).
\end{align*}
Thus \eqref{eq:word} and the energy bound above give
\begin{align*}
 \|\lambda(s)^*S_{N,v}\lambda(s)-D_{r_s}S_{N,v}\|_2
 &=\|U_sS_{N,v}-a_s S_{N,v}\|_{\ell^2(G\times G)}\\
 &\le C_s\,\cE_{G\times G}(S_{N,v})^{1/2}\\
 &\le C_s\sqrt{\frac{\rho}{NQ(w_N)}} .
\end{align*}
Since $S_{N,v}$ and $D_{r_s}$ are self-adjoint, subtracting the
adjoint from the difference in \eqref{eq:conj} gives $[S_{N,v},D_{r_s}]$.
Hence
\[
 \|[S_{N,v},D_{r_s}]\|
 \le 2\|\lambda(s)^*S_{N,v}\lambda(s)-D_{r_s}S_{N,v}\|_2
 \le 2C_s\sqrt{\frac{\rho}{NQ(w_N)}}\longrightarrow0 .
\]
This bound is uniform in $v$. The product rule
\[
 [S_{N,v},D_{pq}]
 =[S_{N,v},D_p]D_q+D_p[S_{N,v},D_q]
\]
extends the convergence to polynomials in the real coordinates $r_s$.
These separate points of $\cK$. Given $f\in C(\cK)$ and $\epsilon>0$,
choose such a polynomial $p$ with $\|f-p\|_\infty<\epsilon$ by
Stone--Weierstrass. Since $\|S_{N,v}\|\le1$ and
$\|D_{f-p}\|\le\|f-p\|_\infty$,
\begin{align*}
 \sup_{\|v\|_2=1}\|[S_{N,v},D_f]\|
 &\le \sup_{\|v\|_2=1}\|[S_{N,v},D_p]\|+2\|D_{f-p}\|,\\
 \limsup_{N\to\infty}\sup_{\|v\|_2=1}\|[S_{N,v},D_f]\|
 &\le 2\|f-p\|_\infty<2\epsilon .
\end{align*}
Letting $\epsilon\downarrow0$ proves \eqref{eq:comm}.
\end{proof}

\begin{proposition}\label{prop:local}
There exist a point $k\in\cK$ and finitely supported nonnegative
unit vectors $z_N\in\ell^2(G)$, indexed by a subsequence of the
positive integers, such that $\{x\cdot h_0:x\in\supp z_N\}$ is
eventually contained in every neighborhood of $k$ and
\begin{equation}\label{eq:rank}
 \frac{q_{w_N}(\lambda(t)z_N,\lambda(s)z_N)}{Q(w_N)}
       \longrightarrow k(s)k(t)\qquad(s,t\in G).
\end{equation}
In particular $0<k\le1$.
\end{proposition}
\begin{proof}
\emph{Localizing the support.}
Since $\lambda(w_N)\ge0$, \eqref{eq:qcs} and density give a
finitely supported unit vector $v_N$ with
$q_{w_N}(v_N,v_N)>(1-1/N)Q(w_N)$. We may take $v_N\ge0$ because
$|\ip{\lambda(g)v}{v}|\le\ip{\lambda(g)|v|}{|v|}$.
By \eqref{eq:S}, $\ip{S_{N,v_N}v_N}{v_N}\to1$.

Fix a compatible metric $d$ on $\cK$. For each $j\ge2$ choose a finite
partition of unity $f_1^2,\ldots,f_\ell^2$ with $f_i\ge0$ continuous
and $\operatorname{diam}(\supp f_i)<1/j$.
For this fixed partition, $\sum_iD_{f_i}^2=I$ and \eqref{eq:comm} gives
\[
 \left\|\sum_iD_{f_i}S_{N,v_N}D_{f_i}-S_{N,v_N}\right\|
 =\left\|\sum_iD_{f_i}[S_{N,v_N},D_{f_i}]\right\|\longrightarrow0
 \qquad(N\to\infty).
\]
It follows that
\[
 \sum_i\ip{S_{N,v_N}D_{f_i}v_N}{D_{f_i}v_N}\longrightarrow1,\qquad
 \sum_i\|D_{f_i}v_N\|_2^2=1.
\]
Starting with $N_1=0$, choose $N=N_j>N_{j-1}$ so that the first
sum exceeds $1-1/j$. The second identity then gives an index $i$
with $D_{f_i}v_N\ne0$ and
\[
 \frac{\ip{S_{N,v_N}D_{f_i}v_N}{D_{f_i}v_N}}{\|D_{f_i}v_N\|_2^2}>1-1/j .
\]
Set $z_N=D_{f_i}v_N/\|D_{f_i}v_N\|_2$. By \eqref{eq:qcs} and
$q_{w_N}(v_N,v_N)\le Q(w_N)$,
\[
 1\ge\frac{q_{w_N}(z_N,z_N)}{Q(w_N)}
 \ge\left(\frac{q_{w_N}(v_N,z_N)}{Q(w_N)}\right)^2
 =\ip{S_{N,v_N}z_N}{z_N}^2>(1-1/j)^2 .
\]
Choose $x_j\in\supp z_{N_j}$. By compactness, the sequence
$\{x_j\cdot h_0\}_{j\ge2}$ has a subsequence converging to some
$k\in\cK$. For each $j$,
all the points $x\cdot h_0$ with $x\in\supp z_{N_j}$ belong to the
support of the chosen $f_i$. Hence along this subsequence
\[
 \sup_{x\in\supp z_{N_j}}d(x\cdot h_0,k)
 \le 1/j+d(x_j\cdot h_0,k)\longrightarrow0 .
\]

\emph{Translating the localized vectors.}
Keep this subsequence and fix $s\in G$. To use the support estimate
for $z_N$, move the self-adjoint operator $D_{r_s}-k(s)I$ to the
second variable. For every unit vector $v$,
\[
 \big|\ip{(D_{r_s}-k(s)I)S_{N,v}z_N}{z_N}\big|
 =\big|\ip{S_{N,v}z_N}{(D_{r_s}-k(s)I)z_N}\big|
 \le\|(D_{r_s}-k(s)I)z_N\|_2 .
\]
Combining this with \eqref{eq:S} and \eqref{eq:conj} gives
\begin{align*}
 &\frac{|q_{w_N}(v,\lambda(s)z_N)-k(s)q_{w_N}(v,z_N)|}{Q(w_N)}\\
 &\quad=\big|\ip{(\lambda(s)^*S_{N,v}\lambda(s)-k(s)S_{N,v})z_N}{z_N}\big|\\
 &\quad\le\|\lambda(s)^*S_{N,v}\lambda(s)-D_{r_s}S_{N,v}\|_2
          +\|(D_{r_s}-k(s)I)z_N\|_2\\
 &\quad\le C_s\sqrt{\frac{\rho}{NQ(w_N)}}+
      \sup_{x\in\supp z_N}|r_s(x\cdot h_0)-r_s(k)|\longrightarrow0 .
\end{align*}
The first term tends to zero by \eqref{eq:growth}, and the second
by continuity of $r_s$ and the support estimate. Neither depends
on $v$, so we may choose $v$ separately for each $N$.
Taking $v=z_N$ and using $q_{w_N}(z_N,z_N)/Q(w_N)\to1$ gives
\[
 \frac{q_{w_N}(z_N,\lambda(s)z_N)}{Q(w_N)}
 \longrightarrow k(s)\le1\qquad(s\in G).
\]
For fixed $s,t\in G$, the symmetry of $q_{w_N}$ gives
\begin{align*}
 &\left|\frac{q_{w_N}(\lambda(t)z_N,\lambda(s)z_N)}{Q(w_N)}-k(s)k(t)\right|\\
 &\quad\le
 \frac{\big|q_{w_N}(\lambda(t)z_N,\lambda(s)z_N)
       -k(s)q_{w_N}(\lambda(t)z_N,z_N)\big|}{Q(w_N)}\\
 &\qquad{}+k(s)\left|\frac{q_{w_N}(z_N,\lambda(t)z_N)}{Q(w_N)}-k(t)\right| .
\end{align*}
The first term tends to zero by the uniform estimate with
$v=\lambda(t)z_N$, and the second by the preceding limit with $t$
in place of $s$. This proves \eqref{eq:rank} along the same subsequence.
\end{proof}

\section{Stabilizer averages and the weight criterion}\label{sec:criterion}

Through Proposition~\ref{prop:unique}, we assume $D(w_N)\le C Q(w_N)$
for all $N$. Take $k$ and $z_N$ as in Proposition~\ref{prop:local}.
We show that $\Stab_G(k)$ is amenable and has infinite index.
Translating averages over this subgroup to distinct cosets will then
give symmetric weights with arbitrarily large $D(w)/Q(w)$.

All limits in $N$ are taken along the subsequence chosen above.
Write
\[
 H=\Stab_G(k),\qquad X=G/H=\{xH:x\in G\}.
\]
By \eqref{eq:action}, $k(xh)=k(x)k(h)$ for every $h\in H$. Since
$k(h)k(h^{-1})=1$ and $0<k\le1$, it follows that $k(h)=1$.
Thus $k$ defines a function on $X$ by $k(xH)=k(x)$. It satisfies
$P_Xk=\rho k$ and $k(eH)=k(e)=1$.

\begin{proposition}\label{prop:H}
The orbit $G\cdot k$ is infinite, the subgroup $H$ is amenable,
and every finite $A\subseteq X$ satisfies
\begin{equation}\label{eq:weak}
             \left(\sum_{x\in A} k(x)\right)^2\le2C|A|.
\end{equation}
\end{proposition}
\begin{proof}
If $X$ were finite, summing $P_Xk=\rho k$ over $X$ would give
\[
 \rho\sum_{x\in X}k(x)
 =\sum_s\mu(s)\sum_{x\in X}k(sx)
 =\sum_{x\in X}k(x),
\]
since each $s$ permutes $X$. As $k>0$, this would force $\rho=1$,
contrary to $0<\rho<1$ in Lemma~\ref{lem:gap}. Hence the orbit
$G\cdot k$, which is in bijection with $X$, is infinite.

For a weight $b$ on $G$ consider the positive trace-class operator
\[
 T_N=\pi(b)p_{z_N}=\sum_s b(s)p_{\lambda(s) z_N},\qquad
 \Tr(T_N)=\|b\|_1.
\]
Each projection has trace one. Since $b$ has finite support
independent of $N$, we can apply \eqref{eq:rank} term by term.
Using \eqref{eq:HS}, Lemma~\ref{lem:trace} and $D(w_N)\le C Q(w_N)$,
we obtain
\begin{align}
 \left(\sum_s b(s)k(s)\right)^2
 &=\lim_N\sum_{s,t} b(s)b(t)
            \frac{q_{w_N}(\lambda(s) z_N,\lambda(t) z_N)}{Q(w_N)}\notag\\
 &=\lim_N\frac{\ip{\pi(w_N)T_N}{T_N}_2}{Q(w_N)}
 \le 2C\|b\|_1\limsup_N\|T_N\|. \label{eq:two}
\end{align}
Two choices of $b$ give the remaining assertions.

\smallskip
\noindent\emph{Distinct cosets.}
The estimate \eqref{eq:weak} is immediate for $A=\varnothing$.
For a nonempty finite $A\subseteq X$, choose one representative
of each coset in $A$ and let $b$ be the indicator of the set of
representatives. The points $s\cdot k$ with $s\in\supp b$ are
distinct. Choose pairwise disjoint neighborhoods of these points.
By Proposition~\ref{prop:local}, for large $N$ the sets
\[
 \{x\cdot h_0:x\in\supp(\lambda(s)z_N)\}
   =s\cdot\{x\cdot h_0:x\in\supp z_N\}
\]
lie in the respective neighborhoods. Thus the vectors $\lambda(s)z_N$
have disjoint supports and are orthonormal. It follows that $T_N$
is a nonzero orthogonal projection for all sufficiently large $N$.
Since $\|b\|_1=|A|$ and $k(sH)=k(s)$, \eqref{eq:two} yields
\[
 \left(\sum_{x\in A}k(x)\right)^2
 =\left(\sum_{s\in G}b(s)k(s)\right)^2
 \le 2C\|b\|_1\limsup_N\|T_N\|
 =2C|A|,
\]
which is \eqref{eq:weak}.

\smallskip
\noindent\emph{A single coset.}
Let $b$ be any finitely supported probability on $H$. By \eqref{eq:HS},
\[
 \|T_N\|\le\|T_N\|_2\le\|\pi(b)\|\,\|p_{z_N}\|_2
 =\|\lambda_G(b)\|=\|\lambda_H(b)\|.
\]
Since $k|_H=1$ and $\|b\|_1=1$, \eqref{eq:two} gives
$1\le2C\|\lambda_H(b)\|$. If $H$ were nonamenable,
Lemma~\ref{lem:gap} would give such a $b$ with $\|\lambda_H(b)\|<1$.
For each $j\ge1$ the $j$-fold convolution power
\[
 b^{*j}(h)=\sum_{\substack{h_1,\ldots,h_j\in H\\h_1\cdots h_j=h}}
                b(h_1)\cdots b(h_j)\qquad(h\in H)
\]
is nonnegative, has finite support in $(\supp b)^j$ and satisfies
$\sum_{h\in H}b^{*j}(h)=(\sum_{h\in H}b(h))^j=1$.
Applying the bound to this probability gives the contradiction
\[
 1\le 2C\|\lambda_H(b^{*j})\|
 =2C\|\lambda_H(b)^j\|
 \le 2C\|\lambda_H(b)\|^j\longrightarrow0 .
 \qedhere
\]
\end{proof}

\Needspace{20\baselineskip}
We next show that \F{} averages in $H$ concentrate at $k$ uniformly
over $\cK$. The estimate \eqref{eq:weak} puts $k$ in weak $\ell^2(X)$.
Raising $k$ to a power slightly larger than one gives a vector in
$\ell^2(X)$ with arbitrarily small energy and value one at $eH$.

\begin{lemma}\label{lem:cutoff}
For $0<t\le1$ the function $f_t=k^{1+t}$ belongs to $\ell^2(X)$,
$f_t(eH)=1$, and $\cE_X(f_t)\to0$ as $t\downarrow0$.
\end{lemma}
\begin{proof}
We have $f_t(eH)=k(eH)^{1+t}=1$. Applying \eqref{eq:weak} to finite
subsets of $\{k>u\}$ gives $|\{k>u\}|\le2C/u^2$ for $u>0$.
Since $k\le1$,
\[
 \|f_t\|_2^2=(2+2t)\int_0^1 u^{1+2t}|\{k>u\}|\,du
 \le 4C(1+t)\int_0^1 u^{2t-1}\,du=\frac{2C(1+t)}{t}.
\]
Put $a_s(x)=k(sx)/k(x)$. By \eqref{eq:harnack}, these ratios range
over a fixed compact subinterval of $(0,\infty)$ for $s\in\supp\mu$.
Thus $|a_s(x)^t-1|\le L_0t$ uniformly by the mean value theorem.
Since $f_t(sx)=a_s(x)^{1+t}f_t(x)$ and
$\sum_s\mu(s)a_s(x)=(P_Xk)(x)/k(x)=\rho$, \eqref{eq:ground} yields
\begin{align*}
 \cE_X(f_t)
 &=\frac12\sum_{s,x}\mu(s)a_s(x)|f_t(x)|^2|a_s(x)^t-1|^2\\
 &\le\frac{\rho L_0^2t^2}{2}\|f_t\|_2^2\\
 &\le\frac{\rho L_0^2t^2}{2}\cdot\frac{2C(1+t)}{t}
 = C\rho L_0^2t(1+t)\longrightarrow0\qquad(t\downarrow0).
 \qedhere
\end{align*}
\end{proof}

\setlength{\abovedisplayskip}{6pt plus 2pt minus 3pt}
\setlength{\belowdisplayskip}{6pt plus 2pt minus 3pt}
\setlength{\jot}{2.5pt}
To compare the translates of $z\in\cK$ with $k$, we lift $f_t$ from
$X$ to $G$ and apply \eqref{eq:word} to the lift with each of the two
eigenfunctions.

\begin{proposition}\label{prop:unique}
Let $\{A_m\}_{m\ge1}$ be a left \F{} sequence in $H$. For every
neighborhood $V$ of $k$ in $\cK$,
\begin{equation}\label{eq:uniform}
 \epsilon_m(V):=\sup_{z\in\cK}\frac{|\{h\in A_m:h\cdot z\notin V\}|}{|A_m|}
 \longrightarrow0 .
\end{equation}
In particular, $\delta_k$ is the only $H$-invariant Borel probability
measure on $\cK$.
\end{proposition}
\begin{proof}
\emph{Lifting vectors from $X$ to $G$.}
Choose representatives $\tau(x)H=x$ with $\tau(eH)=e$. Define
$J_m\colon\ell^2(X)\to\ell^2(G)$ by
\[
 (J_m f)(\tau(x)h)=\frac{f(x)}{\sqrt{|A_m|}}\1_{A_m}(h)
 \qquad(x\in X,\ h\in H).
\]
Summing first over each coset gives
\[
 \|J_m f\|_2^2
 =\sum_{x\in X}\frac{|f(x)|^2}{|A_m|}\sum_{h\in H}\1_{A_m}(h)
 =\|f\|_2^2 .
\]
Write $U_g^X$ and $U_g^G$ for the pullbacks in Lemma~\ref{lem:ground}.
For fixed $g\in G$ put $c(g,x)=\tau(gx)^{-1}g\tau(x)\in H$. Since
$g\tau(x)h=\tau(gx)c(g,x)h$, we have
\[
 (U_g^GJ_m f-J_mU_g^X f)(\tau(x)h)
 =\frac{f(gx)}{\sqrt{|A_m|}}
   \big(\1_{c(g,x)^{-1}A_m}(h)-\1_{A_m}(h)\big).
\]
Consequently, for each $f\in\ell^2(X)$,
\begin{equation}\label{eq:lift}
 \|U_g^GJ_m f-J_mU_g^X f\|_2^2
 =\sum_{x\in X}|f(gx)|^2
       \frac{|c(g,x)^{-1}A_m\triangle A_m|}{|A_m|}
 \longrightarrow0 .
\end{equation}
Indeed, for fixed $x$ the fraction tends to zero by the left \F{}
property, and $2|f(gx)|^2$ is a summable majorant. Thus \eqref{eq:lift}
follows by dominated convergence. Since $\mu$ has finite support,
\[
 \|P_GJ_mf-J_mP_Xf\|_2
 \le\sum_{g\in\supp\mu}\mu(g)\|U_g^GJ_mf-J_mU_g^Xf\|_2\to0 .
\]
Since $J_m$ is an isometry,
\begin{align*}
 |\cE_G(J_m f)-\cE_X(f)|
 &=\big|\ip{(J_mP_X-P_GJ_m)f}{J_m f}\big|\\
 &\le\|(J_mP_X-P_GJ_m)f\|_2\,\|f\|_2\longrightarrow0 .
\end{align*}

\emph{Uniform control of the coordinates.}
For $z\in\cK$ write $a_g^z(y)=z(gy)/z(y)$. Apply \eqref{eq:word}
to the same vector $u\in\ell^2(G)$ with eigenfunctions $z$ and $k$.
Since $C_g$ is independent of the eigenfunction,
\[
 \|(a_g^z-a_g^k)u\|_2
 \le\|a_g^zu-U_g^Gu\|_2+\|U_g^Gu-a_g^ku\|_2
 \le 2C_g\cE_G(u)^{1/2}.
\]
For $h\in A_m$ we have
\[
 (J_mf_t)(h)=|A_m|^{-1/2},\qquad
 a_g^z(h)=(h\cdot z)(g),\qquad a_g^k(h)=k(g),
\]
since $f_t(eH)=1$ and $H$ fixes $k$. Thus for every $z\in\cK$,
\begin{align*}
 \frac1{|A_m|}\sum_{h\in A_m}|(h\cdot z)(g)-k(g)|^2
 &=\sum_{h\in A_m}|(a_g^z(h)-a_g^k(h))(J_mf_t)(h)|^2\\
 &\le\|(a_g^z-a_g^k)J_mf_t\|_2^2
 \le 4C_g^2\cE_G(J_mf_t).
\end{align*}
By the product topology, there are a finite $F\subseteq G$ and
$\delta>0$ such that
$\{z\in\cK:|z(g)-k(g)|<\delta\text{ for all }g\in F\}\subseteq V$.
If $h\cdot z\notin V$, then $|(h\cdot z)(g)-k(g)|\ge\delta$ for some
$g\in F$. Averaging over $A_m$ and taking the supremum over $z$ gives
\[
 \delta^2\epsilon_m(V)
 \le\sup_{z\in\cK}\frac1{|A_m|}\sum_{h\in A_m}\sum_{g\in F}
        |(h\cdot z)(g)-k(g)|^2
 \le 4\left(\sum_{g\in F} C_g^2\right)\cE_G(J_mf_t).
\]
Keep $0<t\le1$ fixed as $m\to\infty$. The energy convergence above yields
\[
 \limsup_{m\to\infty}\epsilon_m(V)
 \le\frac{4}{\delta^2}\left(\sum_{g\in F}C_g^2\right)\cE_X(f_t).
\]
The left side is independent of $t$. Letting $t\downarrow0$ and
using Lemma~\ref{lem:cutoff} proves \eqref{eq:uniform}.

If $\beta$ is an $H$-invariant probability on $\cK$ and $V$ is an
open neighborhood of $k$, then
\[
 \beta(\cK\setminus V)
 =\int_{\cK}\frac{|\{h\in A_m:h\cdot z\notin V\}|}{|A_m|}\,d\beta(z)
 \le \epsilon_m(V)\longrightarrow0 .
\]
Taking a decreasing neighborhood base at $k$ gives $\beta(\{k\})=1$.
Since $H$ fixes $k$, the measure $\delta_k$ is indeed invariant.
\end{proof}

We next use \eqref{eq:uniform} to separate the two weight tests.
If $0\le a\in c_{00}(G)$, then $w=a*a^*$ is a symmetric weight.
The factorizations $\lambda(w)=\lambda(a)\lambda(a)^*$ and
$\pi(w)=\pi(a)\pi(a)^*$ give
\[
 \ip{\lambda(w)\xi_F}{\xi_F}=\|\lambda(a)^*\xi_F\|_2^2,\qquad
 q_w(v,v)=\ip{\pi(w)p_v}{p_v}_2=\|\pi(a)^*p_v\|_2^2
\]
for every unit vector $v$, by \eqref{eq:HS}. Since $\lambda(w)\ge0$,
\eqref{eq:qcs} reduces the supremum in $Q(w)$ to the diagonal.
Together with \eqref{eq:tests}, this gives
\begin{equation}\label{eq:square}
 \sqrt{D(w)}=\sup_F\|\lambda(a)^*\xi_F\|_2,\qquad
 \sqrt{Q(w)}=\sup_{\|v\|_2=1}\|\pi(a)^*p_v\|_2.
\end{equation}
We will translate an average on $H$ to $n$ distinct cosets.
All $n$ cosets contribute equally to the first test. In the second,
\eqref{eq:uniform} allows us to estimate the contributions using
the restrictions of $v$ to disjoint sets.

\begin{proposition}\label{prop:separation}
Let a countable discrete group $G$ act continuously on a compact
metrizable space $Y$. Let $k\in Y$ have infinite orbit and amenable
stabilizer $H$. Suppose that a left \F{} sequence $\{A_m\}_{m\ge1}$
in $H$ satisfies \eqref{eq:uniform} with $Y$ in place of $\cK$ for
every open neighborhood $V$ of $k$. Then for each integer $n\ge1$
there is a sequence $\{w_m\}_{m\ge1}$ of symmetric weights on $G$ with
\[
 D(w_m)\ge n\quad(m\ge1),\qquad \limsup_m Q(w_m)\le1.
\]
\end{proposition}
\begin{proof}
Fix $n$ and choose $x_1,\ldots,x_n\in G$ so that the points
$x_i\cdot k$ are distinct. The cosets $x_iH$ are then disjoint. Set
\[
 \nu_m=|A_m|^{-1}\1_{A_m},\qquad
 a_m=\sum_{i=1}^n\delta_{x_i}*\nu_m,\qquad w_m=a_m*a_m^* .
\]

\noindent\emph{Lower bound for $D$.}
Fix $m$. For each $p$ let $F_p=\bigsqcup_{i=1}^n x_i A_p$, so that
$\xi_{F_p}=n^{-1/2}\sum_j\lambda(x_j)\xi_{A_p}$.
The vector $\lambda(\nu_m)\xi_{A_p}$ is supported in $H$.
Thus the terms with $i\ne j$ vanish in the expansion
\begin{align*}
 \ip{\lambda(a_m)\xi_{A_p}}{\xi_{F_p}}
 &=\frac1{\sqrt n}\sum_{i,j=1}^n
   \ip{\lambda(x_i)\lambda(\nu_m)\xi_{A_p}}{\lambda(x_j)\xi_{A_p}}\\
 &=\sqrt n\,\ip{\lambda(\nu_m)\xi_{A_p}}{\xi_{A_p}}
 =\frac{\sqrt n}{|A_m|}\sum_{h\in A_m}\frac{|hA_p\cap A_p|}{|A_p|}.
\end{align*}
For each $h$ in the fixed finite set $A_m$, the last fraction
tends to $1$ as $p\to\infty$ by the left \F{} property. By
\eqref{eq:square},
\[
 \sqrt{D(w_m)}\ge\|\lambda(a_m)^*\xi_{F_p}\|_2
 \ge\big|\ip{\lambda(a_m)\xi_{A_p}}{\xi_{F_p}}\big|
 \longrightarrow\sqrt n .
\]
This proves $D(w_m)\ge n$ for every $m$.

\smallskip
\noindent\emph{Upper bound for $Q$.}
Choose pairwise disjoint open neighborhoods $V_i$ of $x_i\cdot k$.
Put
\[
 V=\bigcap_{i=1}^n x_i^{-1}\cdot V_i,\qquad
 B=\{y\in G:y\cdot k\in V\}.
\]
Then $V$ is a neighborhood of $k$. The sets $x_iB$ are pairwise
disjoint since $y\in x_iB$ implies $y\cdot k\in V_i$.

As an average of unitaries, $\pi(\nu_m)^*$ is a contraction on
$\cS_2$. For $T\in\cS_2$ its action on the kernel is
\[
 (\pi(\nu_m)^*T)(y,z)=\frac1{|A_m|}\sum_{h\in A_m}T(hy,hz).
\]
Let $T_B=\1_{B\times B}T$. Fix $(y,z)\in G\times G$. Since
$hy\notin B$ exactly when $h\cdot(y\cdot k)\notin V$, applying
\eqref{eq:uniform} at $y\cdot k$ and $z\cdot k$ gives
\[
 \big|\{h\in A_m:(hy,hz)\notin B\times B\}\big|
 \le 2\epsilon_m(V)|A_m|.
\]
The exceptional set may depend on $(y,z)$. Applying Cauchy--Schwarz
before summing over the coordinates gives
\begin{align*}
 |(\pi(\nu_m)^*(T-T_B))(y,z)|^2
 &=\frac1{|A_m|^2}
   \left|\sum_{\substack{h\in A_m\\(hy,hz)\notin B\times B}}T(hy,hz)\right|^2\\
 &\le\frac{2\epsilon_m(V)}{|A_m|}\sum_{h\in A_m}|T(hy,hz)|^2 .
\end{align*}
For each $h$, the map $(y,z)\mapsto(hy,hz)$ permutes $G\times G$.
Summing over $(y,z)$ therefore gives
\[
 \|\pi(\nu_m)^*(T-T_B)\|_2^2
 \le \frac{2\epsilon_m(V)}{|A_m|}
      \sum_{h\in A_m}\sum_{y,z\in G}|T(hy,hz)|^2
 =2\epsilon_m(V)\|T\|_2^2 .
\]

Now fix a unit vector $v\in\ell^2(G)$ and put
$u_i=\lambda(x_i)^*v$ and $T=\sum_{i=1}^n p_{u_i}$. Then
\[
 \pi(a_m)^*p_v=\pi(\nu_m)^*\sum_{i=1}^n\pi(x_i)^*p_v
              =\pi(\nu_m)^*T,\qquad
 \|T\|_2\le\sum_{i=1}^n\|p_{u_i}\|_2=n .
\]
The compression $T_B$ equals $\sum_i(\1_Bu_i)(\1_Bu_i)^*$.
Since $\|uu^*\|_2=\|u\|_2^2$ and the sets $x_iB$ are disjoint,
\[
 \|T_B\|_2\le\sum_i\|\1_Bu_i\|_2^2
 =\sum_i\sum_{y\in B}|v(x_i y)|^2
 =\sum_i\|\1_{x_iB}v\|_2^2\le\|v\|_2^2=1 .
\]
Combining the estimates, we get
\begin{align*}
 \|\pi(a_m)^*p_v\|_2
 &\le\|\pi(\nu_m)^*T_B\|_2+\|\pi(\nu_m)^*(T-T_B)\|_2\\
 &\le\|T_B\|_2+\sqrt{2\epsilon_m(V)}\,\|T\|_2
 \le 1+n\sqrt{2\epsilon_m(V)} .
\end{align*}
The neighborhood $V$ was chosen independently of $m$ and $v$.
Taking the supremum over $v$ in \eqref{eq:square} yields
\[
 Q(w_m)\le\bigl(1+n\sqrt{2\epsilon_m(V)}\bigr)^2 .
\]
With $n$ fixed, \eqref{eq:uniform} gives $\limsup_m Q(w_m)\le1$.
\end{proof}

In Proposition~\ref{prop:separation}, uniqueness of the $H$-invariant
probability $\delta_k$ also implies \eqref{eq:uniform}. Indeed, if
\eqref{eq:uniform} failed for an open neighborhood $V$ of $k$, we could
pass to a subsequence and choose $z_m\in Y$ and a fixed $c>0$ such that
\[
 \beta_m=\frac1{|A_m|}\sum_{h\in A_m}\delta_{h\cdot z_m},
 \qquad \beta_m(Y\setminus V)\ge c .
\]
Since $Y$ is compact and metrizable, a further subsequence converges
weak$^*$ to a probability $\beta$. For each $s\in H$ and $f\in C(Y)$,
\[
 \left|\int_Y\big(f(s\cdot z)-f(z)\big)\,d\beta_m(z)\right|
 \le\|f\|_\infty\frac{|sA_m\triangle A_m|}{|A_m|}\longrightarrow0 .
\]
Thus $\beta$ is $H$-invariant. Since $Y\setminus V$ is closed,
$\beta(Y\setminus V)\ge\limsup_m\beta_m(Y\setminus V)\ge c$,
contradicting $\beta=\delta_k$.

\Needspace{11\baselineskip}
\begin{theorem}\label{thm:weights}
\WeightCriterion{\[\ComparisonFormula\]}
\end{theorem}
\begin{proof}
If $\Gamma$ is amenable, choose a left \F{} sequence $\{F_m\}_{m\ge1}$. Then
\[
 \ip{\lambda(g)\xi_{F_m}}{\xi_{F_m}}
   =\frac{|gF_m\cap F_m|}{|F_m|}
   =1-\frac{|gF_m\triangle F_m|}{2|F_m|}\longrightarrow 1
       \qquad(g\in\Gamma).
\]
Testing \eqref{eq:D} on $F_m$ and \eqref{eq:Q} on
$\xi_{F_m}$ gives
\begin{align*}
 \sum_g w(g)\frac{|gF_m\cap F_m|}{|F_m|}
 &\le D_\Gamma(w)\le\|w\|_1,\\
 \sum_g w(g)\left(\frac{|gF_m\cap F_m|}{|F_m|}\right)^2
 &\le Q_\Gamma(w)\le\|w\|_1 .
\end{align*}
The upper bounds follow from Cauchy--Schwarz. Both sums tend to
$\|w\|_1$ since $w$ has finite support.

Conversely, suppose \eqref{eq:comparison} holds for symmetric weights
and $\Gamma$ is nonamenable. Choose a finitely generated nonamenable
subgroup $G$ by Lemma~\ref{lem:gap}. By Lemma~\ref{lem:restriction},
extension by zero preserves both tests, so the same comparison holds
on $G$ with the same constant $C$. In particular, the symmetric
weights in \eqref{eq:powers} satisfy $D_G(w_N)\le C Q_G(w_N)$,
and hence \eqref{eq:growth} holds.

Choose $k\in\cK$ as in Proposition~\ref{prop:local}.
By Proposition~\ref{prop:H}, its orbit is infinite and its stabilizer
$H$ is amenable. Choose a left \F{} sequence in $H$.
Proposition~\ref{prop:unique} gives \eqref{eq:uniform} for this sequence.
We may therefore apply Proposition~\ref{prop:separation} to $Y=\cK$
with an integer $n>C$. The resulting weights $\widetilde w_m$ are symmetric, so
\[
 n\le\limsup_{m\to\infty} D_G(\widetilde w_m)
 \le C\limsup_{m\to\infty} Q_G(\widetilde w_m)\le C ,
\]
contrary to the choice of $n$.
\end{proof}

\section{Signed square roots and the main theorem}\label{sec:finite}

We now relate the weight criterion to the norm comparison in
Section~\ref{sec:intro}. For a weight $w$ on $\Gamma$, let
$\varphi_\varepsilon(g)=\varepsilon_g\sqrt{w(g)}$, where
$\varepsilon_g\in\{-1,1\}$ on $\supp w$ and $\varepsilon_g=1$ elsewhere.

\begin{proposition}\label{prop:finite}
For every weight $w$ on $\Gamma$,
\begin{equation}\label{eq:signed}
 \max_\varepsilon\|\varphi_\varepsilon\|_M\le\sqrt{Q(w)},\qquad
 \sqrt{D(w)}\le2\sqrt3\max_\varepsilon\|\varphi_\varepsilon\|_{\cb}.
\end{equation}
\end{proposition}
\begin{proof}
\emph{The multiplier norm.}
Fix a choice of signs and $T\in\VN(\Gamma)$. Put
$b(g)=\varepsilon_g(T\delta_e)(g)$. Then $b\in\ell^2(\Gamma)$ and
$\|b\|_2=\|T\delta_e\|_2$. By \eqref{eq:finite} and \eqref{eq:tests},
\[
 \|T_{\varphi_\varepsilon}(T)\|
 =\|\lambda(\sqrt w\,b)\|
 \le\sqrt{Q(w)}\,\|b\|_2
 =\sqrt{Q(w)}\,\|T\delta_e\|_2
 \le\sqrt{Q(w)}\,\|T\|.
\]
Taking the supremum over $\|T\|\le1$ and then over the signs proves
the first inequality.

\smallskip
\noindent\emph{The completely bounded norm.}
Fix a nonempty finite $F\subseteq\Gamma$. Following Theorem~0.1(iv)
in~\cite{Pisier}, we test $\sqrt w$ on products from $F$ and $F^{-1}$.
Write
\[
 r_x=\sum_{y\in F}w(xy^{-1}),\qquad
 c_y=\sum_{x\in F}w(xy^{-1}),\qquad
 W=\sum_{x\in F}r_x=\sum_{y\in F}c_y .
\]
The bound on $\sqrt{W/|F|}$ is trivial if $W=0$, so assume $W>0$.

To control both the rows and the columns, put
\[
 b_{xy}=\frac{\sqrt{w(xy^{-1})}}{\sqrt{r_x}+\sqrt{c_y}},\qquad
 B_g=[\1_{\{xy^{-1}=g\}}b_{xy}]_{x,y\in F}
 \quad(g\in\supp w),
\]
with $0/0=0$. For $r_x>0$ and $c_y>0$, respectively, we have
\[
 \sum_y b_{xy}^2\le\frac1{r_x}\sum_y w(xy^{-1})=1,\qquad
 \sum_x b_{xy}^2\le\frac1{c_y}\sum_x w(xy^{-1})=1 .
\]
A zero row or column sum makes the corresponding row or column of
$[b_{xy}]$ zero. For fixed $g$, the relation $x=gy$ allows at most
one nonzero entry of $B_g$ in each row and each column. Consequently,
\[
 \sum_g B_g B_g^*=\operatorname{diag}_{x\in F}
       \left(\sum_y b_{xy}^2\right)\le I,\qquad
 \sum_g B_g^* B_g=\operatorname{diag}_{y\in F}
       \left(\sum_x b_{xy}^2\right)\le I .
\]

Let $\{\sigma_g\}_{g\in\supp w}$ be independent Rademacher functions
on $[0,1]$. Consider the functions $Z\in L^\infty([0,1];\cB(\ell^2(F)))$
with prescribed coefficients
\begin{equation}\label{eq:coefficients}
 \int_0^1\sigma_g(t)Z(t)\,dt=B_g\qquad(g\in\supp w).
\end{equation}
By orthogonality, $\sum_g\sigma_g B_g$ is a solution. The other solutions
differ from it by matrices with entries in the common kernel of the functionals
$f\mapsto\int_0^1\sigma_g(t)f(t)\,dt$. Thus the quotient norm of
$\sum_g\sigma_g B_g$ at matrix size $|F|$ is the infimum of
$\|Z\|_\infty=\operatorname*{ess\,sup}_t\|Z(t)\|$ over the solutions of
\eqref{eq:coefficients}. Proposition~2.12 in~\cite{HM}, applied with
$|\supp w|$ Rademacher functions, gives
\[
 \inf_Z\|Z\|_\infty
 \le\sqrt3\,\max\left\{
   \left\|\sum_g B_gB_g^*\right\|^{1/2},
   \left\|\sum_g B_g^*B_g\right\|^{1/2}
 \right\}\le\sqrt3 .
\]
For the trace-class form of this Khintchine inequality, see
Theorem~0.1 in~\cite{LP}.

Fix any solution $Z$ and let $A=[\sqrt{w(xy^{-1})}\,b_{xy}]_{x,y\in F}$.
For $g=xy^{-1}\in\supp w$, \eqref{eq:coefficients} gives
\begin{align*}
 \int_0^1\varphi_{\sigma(t)}(xy^{-1})Z(t)_{xy}\,dt
 &=\sqrt{w(g)}\left(\int_0^1\sigma_g(t)Z(t)\,dt\right)_{xy}\\
 &=\sqrt{w(g)}(B_g)_{xy}=A_{xy},
\end{align*}
where $\sigma(t)=\{\sigma_g(t)\}_{g\in\supp w}$. If $xy^{-1}\notin\supp w$,
both sides vanish. By \eqref{eq:schur} in Lemma~\ref{lem:Fourier},
\begin{align*}
 \|A\|&\le\int_0^1
       \big\|[\varphi_{\sigma(t)}(xy^{-1})Z(t)_{xy}]_{x,y\in F}\big\|\,dt\\
 &\le\int_0^1\|\varphi_{\sigma(t)}\|_{\cb}\,\|Z(t)\|\,dt
 \le\max_\varepsilon\|\varphi_\varepsilon\|_{\cb}\,\|Z\|_\infty .
\end{align*}
Since $A$ is independent of $Z$, taking the infimum gives
$\|A\|\le\sqrt3\max_\varepsilon\|\varphi_\varepsilon\|_{\cb}$.

Summing $(\sqrt{r_x}+\sqrt{c_y})A_{xy}=w(xy^{-1})$ and using
$\|\sqrt r\|_2=\|\sqrt c\|_2=\sqrt W$ yields
\begin{align*}
 W&=\ip{A\1_F}{\sqrt r}+\ip{A\sqrt c}{\1_F}\\
 &\le\|A\|\,\|\1_F\|_2\big(\|\sqrt r\|_2+\|\sqrt c\|_2\big)
 =2\|A\|\sqrt{W|F|}.
\end{align*}
Dividing by $\sqrt{W|F|}$ gives
$\sqrt{W/|F|}\le 2\sqrt3\max_\varepsilon\|\varphi_\varepsilon\|_{\cb}$.
Taking the supremum over $F$ proves \eqref{eq:signed}, since
$D(w)=\sup_F W/|F|$ by \eqref{eq:D}.
\end{proof}

\Needspace{14\baselineskip}
\begin{theorem}[Main Theorem]\label{thm:main}
\MainResult
\end{theorem}
\begin{proof}
\textup{(i) $\Rightarrow$ (ii).}
Choose a left \F{} sequence $\{F_m\}_{m\ge1}$ in $\Gamma$ and let
$u_g$ denote the canonical unitaries of $C^*(\Gamma)$.
For $\varphi\in MA(\Gamma)$ and $a\in c_{00}(\Gamma)$, we may use
$\ip{\lambda(g)\xi_{F_m}}{\xi_{F_m}}\to1$ term by term to obtain
\begin{align*}
 \left|\sum_g a(g)\varphi(g)\right|
 &=\lim_m\left|\sum_g a(g)\varphi(g)\ip{\lambda(g)\xi_{F_m}}{\xi_{F_m}}\right|\\
 &=\lim_m\big|\ip{T_\varphi(\lambda(a))\xi_{F_m}}{\xi_{F_m}}\big|\\
 &\le\|\varphi\|_M\|\lambda(a)\|
 \le\|\varphi\|_M\left\|\sum_g a(g)u_g\right\|.
\end{align*}
Thus $\varphi$ defines a functional of norm at most $\|\varphi\|_M$
on $C^*(\Gamma)$. Since $B(\Gamma)=C^*(\Gamma)^*$, \eqref{eq:chain}
gives
\[
 \|\varphi\|_M\le\|\varphi\|_{\cb}\le\|\varphi\|_B\le\|\varphi\|_M .
\]

\textup{(ii) $\Rightarrow$ (iii).}
First, $MA(\Gamma)$ is complete in the multiplier norm.
Testing on point masses gives $\|\psi\|_\infty\le\|\psi\|_M$.
If $m_{\varphi_j}\to T$ in $\cB(A(\Gamma))$, then
$\{\varphi_j\}_{j\ge1}$ converges uniformly to some $\varphi$.
Since point evaluations are continuous on $A(\Gamma)$, we have
\[
 (Tu)(g)=\lim_j(m_{\varphi_j}u)(g)=\varphi(g)u(g)
 \qquad(u\in A(\Gamma),\ g\in\Gamma).
\]
Hence $T=m_\varphi$ and $\varphi\in MA(\Gamma)$.

For each $d\ge1$, let $X=[X_{ij}]$ range over the unit ball of
$M_d(\VN(\Gamma))$ and $\xi,\eta$ over the unit sphere of
$\mathbb C^d\otimes\ell^2(\Gamma)$. Consider the linear functionals
\[
 \varphi\longmapsto\ip{(\id_{M_d}\otimes T_\varphi)(X)\xi}{\eta}
 \quad\text{on }MA(\Gamma).
\]
Since $\|X_{ij}\|\le1$, Cauchy--Schwarz gives
\begin{align*}
 \big|\ip{(\id_{M_d}\otimes T_\varphi)(X)\xi}{\eta}\big|
 &\le\sum_{i,j=1}^d\big|\ip{T_\varphi(X_{ij})\xi_j}{\eta_i}\big|\\
 &\le\|\varphi\|_M\left(\sum_j\|\xi_j\|_2\right)
                   \left(\sum_i\|\eta_i\|_2\right)
 \le d\|\varphi\|_M .
\end{align*}
Thus each functional is continuous. For fixed $\varphi\in MA(\Gamma)$
the supremum of their absolute values over all $d,X,\xi,\eta$ is
$\|\varphi\|_{\cb}$, finite by \textup{(ii)}. The uniform boundedness
principle gives $\sup_{\|\varphi\|_M\le1}\|\varphi\|_{\cb}<\infty$,
which implies \textup{(iii)}.

\textup{(iii) $\Rightarrow$ (i).}
For every weight $w$ the functions $\varphi_\varepsilon$ have finite
support. Thus Proposition~\ref{prop:finite} and \textup{(iii)} give
\[
 \sqrt{D(w)}
 \le 2\sqrt3\max_\varepsilon\|\varphi_\varepsilon\|_{\cb}
 \le 2\sqrt3 K\max_\varepsilon\|\varphi_\varepsilon\|_M
 \le 2\sqrt3 K\sqrt{Q(w)} .
\]
Thus \eqref{eq:comparison} holds with $C=12K^2$.
Theorem~\ref{thm:weights} gives amenability.
\end{proof}

\medskip
\noindent
\textbf{AI Use Statement.}
We used OpenAI's ChatGPT to explore mathematical ideas,
particularly in the localization argument and the analysis
of the stabilizer (Lemma~\ref{lem:energy} through Proposition~\ref{prop:unique}),
and to help review the proofs and edit the text. We independently checked the mathematical
arguments, revised them where necessary and take full responsibility
for the manuscript.

\Needspace{12\baselineskip}
\begingroup
\small

\bigskip
\noindent
\begin{minipage}{\linewidth}
\textsc{Zhe Dong}\\
School of Mathematical Sciences, Zhejiang University, Hangzhou 310027, China\\
\textit{E-mail address:} \href{mailto:dongzhe@zju.edu.cn}{dongzhe@zju.edu.cn}\\[1.2ex]
\textsc{Jicheng Tao}\\
Department of Mathematics, China Jiliang University, Hangzhou 310018, China\\
\textit{E-mail address:} \href{mailto:taojc@cjlu.edu.cn}{taojc@cjlu.edu.cn}\\[1.2ex]
\textsc{Yafei Zhao}\\
Department of Mathematics, Zhejiang International Studies University,
Hangzhou 310023, China\\
\textit{E-mail address:} \href{mailto:yfzhao@zisu.edu.cn}{yfzhao@zisu.edu.cn}
\end{minipage}
\endgroup
\end{document}